\documentclass[11pt]{article}
\usepackage[a4paper,margin=28mm]{geometry}
\usepackage{amsmath,amssymb,amsthm,mathtools}
\usepackage[numbers,sort&compress]{natbib}
\usepackage[hidelinks]{hyperref}
\usepackage{microtype}
\newtheorem{theorem}{Theorem}[section]
\newtheorem{proposition}[theorem]{Proposition}
\newtheorem{lemma}[theorem]{Lemma}
\newtheorem{corollary}[theorem]{Corollary}
\theoremstyle{remark}

\newcommand{\T}{\mathbb T}
\newcommand{\R}{\mathbb R}
\newcommand{\eps}{\epsilon}
\newcommand{\dd}{\,\mathrm d}
\newcommand{\Div}{\operatorname{div}}
\newcommand{\Curl}{\operatorname{curl}}
\newcommand{\A}{\mathbb A}
\newcommand{\W}{\mathcal W_\delta}
\newcommand{\N}[1]{\left\|#1\right\|_2}

\newcommand{\Rea}{\operatorname{Re}}
\allowdisplaybreaks
\title{Nonlinear concentration and optimal affine pressure recovery\newline
for a three-dimensional hyperbolic relaxation of Navier--Stokes}
\author{Leyang Wang\textsuperscript{*}\qquad Wenlong Lin\\[2mm]
\small Mathematics and Science College, Shanghai Normal University,\\[-1mm]
\small Shanghai 200234, China\\[1mm]
\small \textsuperscript{*}Corresponding author. E-mail:
\href{mailto:1000446516@smail.shnu.edu.cn}{1000446516@smail.shnu.edu.cn}\\[-1mm]
\small E-mail (Wenlong Lin):
\href{mailto:1000486631@smail.shnu.edu.cn}{1000486631@smail.shnu.edu.cn}}
\date{}
\begin{document}
\maketitle
\begin{abstract}
We study a two-parameter hyperbolic relaxation of the incompressible
Navier--Stokes equations on the three-dimensional torus, with
$\epsilon/\delta$ in a fixed compact positive interval. For
weighted initial energy $I_\delta\leq m_T\sqrt\delta$, we prove
existence on a prescribed smooth limiting interval and a complete
linearly corrected energy bound
$C_T(\delta^{-1/2}I_\delta^2+\delta^4)$.
We then optimize over all affine maps of the entire initial
pressure, velocity and constitutive tensor. On fully matched
initial-data classes with any radius
$0<\rho_\delta\leq m_T\sqrt\delta$, the smallest
uniform velocity and pressure errors in $L^\infty H^s$ have
orders $\rho_\delta\delta^{-1/4-s/2}$ and
$\rho_\delta\delta^{-3/4-s/2}$, respectively, for $0\leq s\leq2$.
Linearization about a common exact relaxation solution
attains both orders.
The lower bound uses two initially disjoint solenoidal packets.
Their fully matched initial triples satisfy an exact parallelogram
identity, while a later quadratic interaction produces a nonzero
mixed velocity and pressure response. A localized telegraph-wave
construction and a uniform expanding-torus argument quantify this
failure of affine superposition about any smooth background.
Thus $\rho_\delta=o(\delta^{3/4})$ is the sharp pressure-recovery
criterion throughout the affine prediction class; at radius
$O(\delta)$ its sharp Sobolev threshold is $H^{1/2}$.
At small critical energy around zero we also obtain global
smoothness, exponential decay and parameter-uniform Lipschitz stability.
\end{abstract}

\section{Introduction}
We consider
\begin{equation}\label{relax}
\left\{\begin{aligned}
 \eps\partial_t p^{\eps,\delta}+\Div u^{\eps,\delta}&=0,\\
 \partial_tu^{\eps,\delta}+\Div U^{\eps,\delta}
                         +\nabla p^{\eps,\delta}&=0,\\
 \delta\partial_tU^{\eps,\delta}+\nabla u^{\eps,\delta}
              &=u^{\eps,\delta}\otimes u^{\eps,\delta}-U^{\eps,\delta}
\end{aligned}\right.
\end{equation}
on $\T^3=\R^3/\mathbb Z^3$, with scalar $p$, vector $u$ and
$3\times3$ tensor $U$. Tensor divergence is taken row by row,
$(\nabla u)_{ij}=\partial_j u_i$, and the viscosity is one.
The incompressible limit is
\begin{equation}\label{NS}
 \Div u=0,\qquad
 \partial_tu+\Div(u\otimes u)-\Delta u+\nabla p=0,
 \qquad \int_{\T^3}p(t,x)\dd x=0.
\end{equation}
Its constitutive tensor is $U=u\otimes u-\nabla u$.

Artificial compressibility originates in the work of Chorin and
Temam \citep{Chorin,Temam}. First-order relaxation models for
incompressible viscous flow were studied by Brenier, Natalini and
Puel \citep{Brenier}. Huang, Rohde, Yong and Zhang introduced
\eqref{relax} and justified its two-dimensional limit
\citep{HRYZ}; Huang, Rohde and Zhang established three-dimensional
convergence and robust estimates for larger perturbations
\citep{HRZ}. Their auxiliary-system approach provides pressure
estimates that complement the natural weighted energy.
Wang and Lin \citep{WL} used a complete linear response carrying
the initial discrepancy, linearized convection and consistency
forcing. In two dimensions their corrected velocity error is
$O(\delta)$ under derivative-level preparation.

The nonlinear interaction behind that correction changes under
three-dimensional concentration. Set $\W=I-\delta\Delta$ and
\[
 E(z)=\N{\W z}^2,\qquad
 Q(z)=\N{\nabla z}^2+\delta\N{\Delta z}^2.
\]
For mean-zero fields the relevant estimate is
\begin{equation}\label{introproduct}
 \N{\W(z\otimes y)}^2
 \leq C\delta^{-1/2}\{E(z)Q(y)+E(y)Q(z)\}.
\end{equation}
Packets of width $\sqrt\delta$ attain the factor $\delta^{-1/2}$.
This factor places the critical weighted initial energy at
$\sqrt\delta$ and the nonlinear pressure-recovery scale at
$\delta^{3/4}$.

We give estimates in terms of the actual initial energy $I_\delta$.
On each fixed smooth limiting interval, the condition
$I_\delta\leq m_T\sqrt\delta$ gives uniform existence and a
complete linearly corrected energy bounded by
\[
 C_T(\delta^{-1/2}I_\delta^2+\delta^4).
\]
The two terms account for concentrated initial data and smooth
consistency forcing. The proof separates the linear response into
a homogeneous response of size $I_\delta^{1/2}$ and a smooth
forced response of size $\delta$. At the critical endpoint the
dimensionless energy coefficient is required to be small.
For the zero background a spectral gap strengthens this result
to global existence and exponential decay.

The concentration term is attained around every prescribed smooth
background. Given a scale $\rho_\delta$, we add a solenoidal
packet of width $\sqrt\delta$ and amplitude
$\rho_\delta^{1/2}\delta^{-3/4}$. Both the initial constitutive
tensor and the initial Poisson pressure are matched to the total
perturbed velocity. On the expanding rescaled torus the nonlinear
coefficient is $\eta_\delta=\rho_\delta^{1/2}\delta^{-1/4}$,
whereas the smooth background enters with coefficient
$\sqrt\delta$. The complete linear subtraction leaves a
nonzero quadratic profile. Uniform expansion estimates yield
matching lower bounds up to the small critical-energy endpoint.

We further characterize the optimal error among all affine
predictors of the entire initial triple. Such a predictor may
use the prescribed smooth background, the parameters and a fixed
time-dependent forcing, while its dependence on the initial
pressure, velocity and tensor is affine. The complete linear
response belongs to this class. Calibration about the exact relaxation
flow starting from the background initial triple removes its fixed
consistency error. On fully matched energy balls of any positive
radius below the small critical scale,
the reference predictors attain the orders $\rho_\delta\delta^{-1/4-s/2}$ for velocity and
$\rho_\delta\delta^{-3/4-s/2}$ for pressure. These orders are
minimax optimal for $0\leq s\leq2$.

The affine lower bound requires a mixed interaction. We construct
two compactly supported solenoidal profiles with disjoint initial
supports whose leading telegraph waves later overlap. The four
initial states indexed by $0,1,2,12$ satisfy an exact
parallelogram identity even after Poisson and constitutive
matching. Every affine predictor preserves this identity.
The nonlinear output has a nonzero mixed response, yielding a
uniform lower bound for the error of every such predictor.
Nonlinear wave interactions also serve as a probing mechanism
in hyperbolic inverse problems \citep{KLU}; here a smooth
two-packet interaction quantifies affine approximation error.

The resulting pressure-recovery criterion is
$\rho_\delta=o(\delta^{3/4})$, including non-power scales.
At $\beta=1$, the affine pressure-prediction threshold is
$s=1/2$ and the velocity threshold is $s=3/2$.

The estimates use a Fourier compensator in the sense of
\citep{SK}. Quadratic response expansions are developed in a
broader relaxation setting in \citep{GYY}; sharp linear damped-wave
limits are studied in \citep{CH}. For comparison with the
three-dimensional results of \citep{HRZ}, its public preprint
Theorem~2.1 assumes an $O(\eps+\delta)$ squared $H^1$ velocity
discrepancy, and Theorems~2.6--2.7 impose an
$O(\delta^{1/2})$ weighted curl energy. Our packets with
$1/2\leq\beta\leq1$ have squared curl norm
$\delta^{\beta-1}$ and address a different preparation regime.

\section{Preparation and main results}\label{sec:results}
Fix a smooth solution $(p,u)$ of \eqref{NS} on
$[0,T]\times\T^3$. Throughout,
\begin{equation}\label{ratio}
 \eps=\lambda\delta,\qquad
 \lambda\in K=[\lambda_-,\lambda_+]\Subset(0,\infty),
 \qquad 0<\delta\leq1.
\end{equation}
Constants may depend on $K,T$ and finitely many smooth norms of
the prescribed solution. One sufficient collection is
\begin{equation}\label{limitnorms}
 \|u\|_{L^\infty H^{10}}+\|p_t\|_{L^\infty H^8}
 +\|p_{tt}\|_{L^\infty H^8}+\|U_t\|_{L^\infty H^8}.
\end{equation}
They are independent of higher norms of the approximate data.
Unlabelled norms in Sections~\ref{sec:results}--\ref{sec:calibration}
are on $\T^3$.

For $\xi\in2\pi\mathbb Z^3\setminus\{0\}$, $e=\xi/|\xi|$, let
\begin{equation}\label{projection}
 \widehat{\A S}(\xi)=(\widehat S(\xi)e)\otimes e,
 \qquad \widehat{\A S}(0)=0.
\end{equation}
This orthogonal projection satisfies
\begin{equation}\label{active}
 \Div\A S=\Div S,\quad \A\nabla z=\nabla z,
 \quad \Div(I-\A)S=0.
\end{equation}
The inactive tensor follows a forced relaxation equation after
the velocity is known.

For the initial discrepancies
\begin{equation}\label{initialerrors}
 \theta_0=p_0^{\eps,\delta}-p(0),\quad
 v_0=u_0^{\eps,\delta}-u(0),\quad
 R_0=U_0^{\eps,\delta}-U(0),
\end{equation}
assume smoothness for each parameter pair and zero means for
$\theta_0,v_0$. Define the actual weighted initial energy
\begin{equation}\label{prep}
 I_\delta=\eps\N{\W\theta_0}^2+\N{\W v_0}^2
                       +\delta\N{\W\A R_0}^2.
\end{equation}
The identity
\begin{equation}\label{Widentity}
 \N{\W f}^2=\N f^2+2\delta\N{\nabla f}^2
                                      +\delta^2\N{\Delta f}^2
\end{equation}
shows how this energy accommodates spatial concentration.

Write $B_u(z)=u\otimes z+z\otimes u$. The complete linear
response $(\pi,a,S)$ solves
\begin{equation}\label{corrector}
\left\{\begin{aligned}
 \eps\pi_t+\Div a&=-\eps p_t,\\
 a_t+\Div S+\nabla\pi&=0,\\
 \delta S_t+\nabla a&=B_u(a)-S-\delta U_t,
\end{aligned}\right.
\qquad(\pi,a,S)(0)=(\theta_0,v_0,R_0).
\end{equation}
For active $Z=\A Z$ set
\begin{align}
 P_\delta[r,z,Z]&=\eps\N{\W r}^2+\N{\W z}^2
                         +\delta\N{\W Z}^2,\label{Pdef}\\
 D_\delta[r,z,Z]&=\N{\W Z}^2+\N{\nabla z}^2
  +\delta\N{\Delta z}^2+\delta\N{\nabla r}^2
                         +\delta^2\N{\Delta r}^2.\label{Ddef}
\end{align}
Let $X=(p^{\eps,\delta}-p,u^{\eps,\delta}-u,
\A(U^{\eps,\delta}-U))$, $X_{\rm lin}=(\pi,a,\A S)$, and
\begin{equation}\label{remainder}
 (r,w,Z)=X-X_{\rm lin}.
\end{equation}

\begin{theorem}[Uniform interval and refined nonlinear error]\label{upper}
There are $m_T,\delta_T,C_T>0$ such that if
\begin{equation}\label{criticalprep}
 I_\delta\leq m_T\sqrt\delta,\qquad\delta\leq\delta_T,
\end{equation}
the smooth relaxation solution exists on $[0,T]$ and
\begin{equation}\label{fullandlinear}
 \sup_{t\leq T}\{P_\delta[X]+P_\delta[X_{\rm lin}]\}
 +\int_0^T\{D_\delta[X]+D_\delta[X_{\rm lin}]\}\dd t
                         \leq C_T(I_\delta+\delta^2).
\end{equation}
The nonlinear remainder satisfies the sharper estimate
\begin{equation}\label{remainderenergy}
 \sup_{t\leq T}P_\delta[r,w,Z]
 +\int_0^TD_\delta[r,w,Z]\dd t
                   \leq C_T(\delta^{-1/2}I_\delta^2+\delta^4).
\end{equation}
Consequently, for $0\leq s\leq2$,
\begin{align}\label{upperrates}
 \|w\|_{L^\infty H^s}
   &\leq C_{T,s}\delta^{-s/2}(\delta^{-1/4}I_\delta+\delta^2),\notag\\
 \|r\|_{L^\infty H^s}
   &\leq C_{T,s}\eps^{-1/2}\delta^{-s/2}
                                    (\delta^{-1/4}I_\delta+\delta^2).
\end{align}
\end{theorem}

\begin{theorem}[Global decay at small critical energy]\label{global}
For the zero background, there are $m_\infty,C,\gamma>0$,
depending only on $K$, such that $I_\delta\leq m_\infty\sqrt\delta$
implies a global smooth solution. For all $t\geq0$,
\begin{align}\label{globalfull}
 e^{\gamma t}\{P_\delta[X(t)]+P_\delta[X_{\rm lin}(t)]\}
 +\int_0^te^{\gamma s}\{D_\delta[X(s)]
                      +D_\delta[X_{\rm lin}(s)]\}\dd s
                          &\leq C I_\delta,\\
 e^{\gamma t}P_\delta[r,w,Z](t)
       +\int_0^te^{\gamma s}D_\delta[r,w,Z](s)\dd s
                          &\leq C\delta^{-1/2}I_\delta^2.
                                                    \label{globalrem}
\end{align}
Moreover, for any two solutions in this critical ball with the
same parameters, let $\Delta X=X^{(1)}-X^{(2)}$. Then
\begin{equation}\label{globalstability}
 e^{\gamma t}P_\delta[\Delta X(t)]
 +\int_0^te^{\gamma s}D_\delta[\Delta X(s)]\dd s
                         \leq C P_\delta[\Delta X(0)],\qquad t\geq0.
\end{equation}
\end{theorem}
This condition permits unbounded unweighted initial norms. At
the packet scale $I_\delta\asymp\sqrt\delta$, the initial
velocity can have $L^\infty$ size $\delta^{-1/2}$ and
$H^1$ seminorm $\delta^{-1/4}$.

\begin{theorem}[Sharp concentration about a smooth background]\label{lower}
For the prescribed smooth solution, fix $x_*\in\T^3$. There
are a compactly supported smooth solenoidal profile $\Phi$, and
constants $m_0,\delta_0,\tau_*,c,C>0$, such that the following
holds uniformly on $K$. For any scale
\begin{equation}\label{rhoscale}
 \delta^2\leq\rho_\delta\leq m_0\sqrt\delta,
 \qquad\delta\leq\delta_0,
\end{equation}
periodize the packet
$v_0(x)=\rho_\delta^{1/2}\delta^{-3/4}
\Phi((x-x_*)/\sqrt\delta)$ and choose
\begin{equation}\label{packetdata}
 \begin{aligned}
 u_0^{\eps,\delta}&=u(0)+v_0,\\
 U_0^{\eps,\delta}&=u_0^{\eps,\delta}\otimes u_0^{\eps,\delta}
                                     -\nabla u_0^{\eps,\delta},\\
 p_0^{\eps,\delta}&=-\Delta_{\T^3}^{-1}\Div\Div
              (u_0^{\eps,\delta}\otimes u_0^{\eps,\delta}),
 \qquad \int_{\T^3}p_0^{\eps,\delta}=0.
 \end{aligned}
\end{equation}
Then $c\rho_\delta\leq I_\delta\leq C\rho_\delta$, the solution
exists on $[0,T]$, and at $t_\delta=\delta\tau_*$,
\begin{equation}\label{lowerrates}
 \|w(t_\delta)\|_{H^s}\geq c_s\rho_\delta\delta^{-1/4-s/2},
 \qquad
 \|r(t_\delta)\|_{H^s}\geq c_s\rho_\delta\delta^{-3/4-s/2},
 \quad0\leq s\leq2.
\end{equation}
If $\rho_\delta=o(\sqrt\delta)$, the normalized norms have
positive limits identified by the fixed-scale profiles below.
\end{theorem}

Let $(p_\delta^\circ,u_\delta^\circ,U_\delta^\circ)$ be the
exact relaxation flow starting from
$\mathfrak d_0=(p(0),u(0),U(0))$. Define the reference response by
\begin{equation}\label{calibratedsystem}
 \begin{gathered}
 \left\{\begin{aligned}
 \eps\widetilde\pi_t+\Div\widetilde a&=0,\\
 \widetilde a_t+\Div\widetilde S+\nabla\widetilde\pi&=0,\\
 \delta\widetilde S_t+\nabla\widetilde a
               &=B_{u_\delta^\circ}(\widetilde a)-\widetilde S,
 \end{aligned}\right.\\
 (\widetilde\pi,\widetilde a,\widetilde S)(0)=(\theta_0,v_0,R_0).
 \end{gathered}
\end{equation}
The associated affine predictors are
\begin{equation}\label{calibratedpredictors}
 \mathcal C_u^\delta(\mathfrak d)=u_\delta^\circ+\widetilde a,
 \qquad\mathcal C_p^\delta(\mathfrak d)=p_\delta^\circ+\widetilde\pi.
\end{equation}
Their reference and coefficients are common to the input class.
For the affine approximation problem allow any radius
\begin{equation}\label{affinescale}
 0<\rho_\delta\leq m_0\sqrt\delta,\qquad0<\delta\leq\delta_0.
\end{equation}

For $C_0>0$, let $\mathfrak M_\delta(C_0\rho_\delta)$ be the
set of smooth initial triples $\mathfrak d=(p_0^a,u_0^a,U_0^a)$
with $I_\delta\leq C_0\rho_\delta$, where $u_0^a$ is
solenoidal with the same mean as $u(0)$, and
\begin{equation}\label{matchedclass}
 U_0^a=u_0^a\otimes u_0^a-\nabla u_0^a,\qquad
 p_0^a=-\Delta^{-1}\Div\Div(u_0^a\otimes u_0^a),
 \qquad\int_{\T^3}p_0^a=0.
\end{equation}
For $z=u,p$, an affine predictor is a map
$\mathcal F(\mathfrak d)=\mathcal L\mathfrak d+b$ into
$L^\infty(0,T;H^s)$, with $\mathcal L$ linear on the ambient
space of initial triples. It may depend on the parameters, the
preparation radius and the prescribed background. Define
\begin{equation}\label{minimaxdef}
 \mathfrak E_{z,s}^{\delta}(\rho_\delta)
  =\inf_{\mathcal F\ {\rm affine}}
      \sup_{\mathfrak d\in\mathfrak M_\delta(C_0\rho_\delta)}
       \|z^{\mathfrak d}-\mathcal F(\mathfrak d)\|_{L^\infty(0,T;H^s)},
 \qquad z\in\{u,p\},
\end{equation}
where $z^{\mathfrak d}$ is the corresponding relaxation output.
Subtracting $\mathcal F(\mathfrak d)-z$ gives a corrected field
whose error from the prescribed background $z$ is exactly the
approximation error in \eqref{minimaxdef}. The choice
$\mathcal F=p+\pi$ recovers the complete pressure correction.

\begin{theorem}[Optimal affine prediction on matched data]\label{affineminimax}
Fix $C_0>0$. For sufficiently small $m_0,\delta_0$ in
\eqref{affinescale}, all solutions in the class above exist on
$[0,T]$. For $0\leq s\leq2$, uniformly for $\lambda\in K$,
\begin{align}\label{minimaxrates}
 c_s\rho_\delta\delta^{-1/4-s/2}
  &\leq\mathfrak E_{u,s}^{\delta}(\rho_\delta)
       \leq C_s\rho_\delta\delta^{-1/4-s/2},\notag\\
 c_s\rho_\delta\delta^{-3/4-s/2}
  &\leq\mathfrak E_{p,s}^{\delta}(\rho_\delta)
       \leq C_s\rho_\delta\delta^{-3/4-s/2}.
\end{align}
The reference predictors \eqref{calibratedpredictors} attain
the upper bounds. For $\rho_\delta\geq\delta^2$, the complete
Navier--Stokes-based response also attains these orders.
The lower bounds already
hold on four matched initial states forming a parallelogram.
For the zero background the same bounds hold on $(0,\infty)$,
with constants independent of the time horizon.
\end{theorem}

\begin{corollary}[Sharp uniform recovery thresholds]\label{threshold}
On the matched preparation classes above, uniform pressure
recovery by affine predictors in $L^\infty H^s$ is possible
exactly when
\begin{equation}\label{recovercriterion}
 \rho_\delta=o(\delta^{3/4+s/2}),\qquad0\leq s\leq2.
\end{equation}
For velocity the corresponding condition is
$\rho_\delta=o(\delta^{1/4+s/2})$.
At $\rho_\delta=\delta$, the sharp pressure and velocity
thresholds are $H^{1/2}$ and $H^{3/2}$, respectively.
For power preparation $\rho_\delta=\delta^\beta$,
$\beta>1/2$, the sharp $L^\infty L^2$ affine velocity and
pressure orders are $\delta^{\beta-1/4}$ and
$\delta^{\beta-3/4}$. The same orders hold at
$\rho_\delta=M\sqrt\delta$ for small fixed $M>0$.
\end{corollary}
In particular, a change of affine initial-data predictor preserves
the pressure-recovery threshold. The lower bounds are detected
on a time window $0<t<\delta\tau_1$, with fixed $\tau_1$.

\section{Weighted energy in three dimensions}\label{sec:energy}
\subsection{The compensated linear estimate}
\begin{lemma}\label{linearlemma}
Suppose $r,z$ have zero spatial means, $Z=\A Z$, and
\begin{equation}\label{forced}
 \eps\partial_t r+\Div z=0,\qquad
 \partial_tz+\Div Z+\nabla r=f,\qquad
 \delta\partial_tZ+\nabla z=\A F-Z,
\end{equation}
with $\int f=0$. Under \eqref{ratio}, there is a quadratic energy
$\mathcal E_\delta$ uniformly equivalent to $P_\delta$ and satisfying
\begin{equation}\label{energyestimate}
 \partial_t\mathcal E_\delta+c_KD_\delta
 \leq C_K\mathcal E_\delta
                  +C_K(\N{\W f}^2+\N{\W F}^2).
\end{equation}
If $f=0$, one has the stronger estimate
\begin{equation}\label{energyfzero}
 \partial_t\mathcal E_\delta+c_KD_\delta
                         \leq C_K\N{\W F}^2.
\end{equation}
Moreover, for $\delta\leq1$,
\begin{equation}\label{gap}
 D_\delta\geq c_K P_\delta\geq c'_K\mathcal E_\delta.
\end{equation}
\end{lemma}
\begin{proof}
We give the mode calculation, initially without $\W$.
For $q=|\xi|>0$, $e=\xi/q$ and $s=\sqrt{\delta/\eps}$, set
\[
 R=\sqrt\eps\,\widehat r,\quad V=\widehat z,\quad
 M=\sqrt\delta\,\widehat Z e,\quad G=\widehat Fe,
 \quad \alpha=q/\sqrt\eps,\quad\omega=q/\sqrt\delta,\quad c=1/\delta.
\]
Use longitudinal and transverse components relative to $e$.
The latter are two-dimensional vectors. Put
\begin{equation}\label{symbols}
 \ell=\frac{q\sqrt\delta}{1+\delta q^2},\quad
 d=\frac{q^2}{1+\delta q^2},\quad
 \kappa=\frac{s}{2(1+s^2)}.
\end{equation}
We have $\ell\leq1/2$, $\ell\omega=d$, $d\leq c$,
$\ell^2c^2/d\leq c$ and $1-\kappa s\geq1/2$.
Define, with a small $\eta_0=\eta_0(K)>0$,
\begin{align}
 h_\parallel={}&\tfrac12(|R|^2+|V_\parallel|^2+|M_\parallel|^2)
  +\eta_0\ell\Rea(iV_\parallel\overline{M_\parallel})
  +\eta_0\kappa\ell\Rea(iR\overline{V_\parallel}),\label{hpar}\\
 h_\perp={}&\tfrac12(|V_\perp|^2+|M_\perp|^2)
  +\eta_0\ell\Rea(iV_\perp\cdot\overline{M_\perp}).\label{hperp}
\end{align}
These energies are uniformly equivalent to the basic sums of squares.
For $f=0$, differentiating with the longitudinal equations gives
\begin{align}\label{modeidentity}
 \partial_th_\parallel
 &+(c-\eta_0d)|M_\parallel|^2
    +\eta_0(1-\kappa s)d|V_\parallel|^2
    +\eta_0\kappa s d|R|^2\notag\\
 &=\eta_0(s-\kappa)d\Rea(R\overline{M_\parallel})
   -\eta_0\ell c\Rea(iV_\parallel\overline{M_\parallel})\notag\\
 &\quad+\Rea(G_\parallel\overline{M_\parallel})/\sqrt\delta
   +\eta_0\ell\Rea(iV_\parallel\overline{G_\parallel})/\sqrt\delta.
\end{align}
Since $s$ ranges in a compact subset of $(0,\infty)$,
\[
 \eta_0|s-\kappa|d|R||M_\parallel|
 \leq\tfrac14\eta_0\kappa s d|R|^2+C_K\eta_0c|M_\parallel|^2.
\]
Similarly the second term on the right of \eqref{modeidentity} is
at most $\eta_0d|V_\parallel|^2/8+C_K\eta_0c|M_\parallel|^2$.
The source terms are bounded by
$c|M_\parallel|^2/8+\eta_0d|V_\parallel|^2/8+C_K|G_\parallel|^2$.
Choosing $\eta_0$ small yields dissipation comparable to
\[
 c|M_\parallel|^2+d|V_\parallel|^2+\kappa s d|R|^2.
\]
The transverse calculation deletes the $R$ terms and sums over its
two components. A nonzero $f$ adds only terms bounded by
$C_K(h_\parallel+h_\perp+|\widehat f|^2)$, because the cross
coefficients are bounded.

Apply this calculation to $\W(r,z,Z)$ and sum the modes.
The velocity symbol is $d(1+\delta q^2)^2=q^2+\delta q^4$.
For the pressure,
$\eps\kappa s=\delta/[2(1+s^2)]$, which is uniformly comparable
to $\delta$ on $K$. The active tensor at frequency zero vanishes
by definition. This proves \eqref{energyestimate} and the stated
energy equivalence. When $f=0$ the preceding calculation has
no undifferentiated energy term, proving \eqref{energyfzero}.
To obtain \eqref{gap}, note that $q\geq2\pi$ and
$q^2/(1+\delta q^2)\geq(2\pi)^2/(1+(2\pi)^2)$ for
$\delta\leq1$. The velocity and pressure dissipations divided
by their corresponding weighted energies are comparable to this
symbol; the tensor ratio is $1/\delta\geq1$.
\end{proof}

\subsection{The concentration factor in the product estimate}
For mean-zero fields, keep $E,Q$ as defined in the introduction.
\begin{lemma}[Three-dimensional product bound]\label{product}
For $0<\delta\leq1$ and smooth mean-zero vector fields $z,y$ on
$\T^3$, estimate \eqref{introproduct} holds. Moreover,
\begin{equation}\label{smoothproduct}
 \N{\W B_b(z)}^2\leq C_b E(z),\qquad
 C_b\leq C\|b\|_{W^{2,\infty}}^2
\end{equation}
for smooth $b$, with no mean restriction on $b$.
\end{lemma}
\begin{proof}
Sobolev interpolation and Poincare's inequality \citep{Adams} give
\begin{equation}\label{GN}
 \|z\|_4^2\leq C\N z^{1/2}\N{\nabla z}^{3/2},\quad
 \|z\|_\infty^2\leq C\N z^{1/2}\N{\Delta z}^{3/2},\quad
 \|\nabla z\|_4^2\leq C\N{\nabla z}^{1/2}\N{\Delta z}^{3/2}.
\end{equation}
In particular,
\begin{equation}\label{scaledGN}
 \|z\|_\infty^2\leq C\delta^{-3/2}E(z),\quad
 \N{\nabla z}\leq C\delta^{-1/2}E(z)^{1/2},\quad
 \N{\Delta z}\leq\delta^{-1}E(z)^{1/2}.
\end{equation}
Expand
\[
 \W(z\otimes y)=z\otimes y-\delta\left(
 \Delta z\otimes y+z\otimes\Delta y
          +2\sum_j\partial_jz\otimes\partial_jy\right).
\]
By \eqref{GN} and \eqref{scaledGN},
\begin{align*}
 \|z\otimes y\|_2^2
 &\leq C(\N z\N y)^{1/2}
                   (\N{\nabla z}\N{\nabla y})^{3/2}\\
 &\leq C\delta^{-1/2}\sqrt{E(z)E(y)}
                             \N{\nabla z}\N{\nabla y}\\
 &\leq C\delta^{-1/2}\{E(z)Q(y)+E(y)Q(z)\}.
\end{align*}
The Laplacian terms obey, for example,
\[
 \delta^2\|z\|_\infty^2\N{\Delta y}^2
 \leq C\delta^{1/2}E(z)\N{\Delta y}^2
 \leq C\delta^{-1/2}E(z)Q(y).
\]
The gradient cross terms are bounded by
\begin{align*}
 \delta^2\|\nabla z\|_4^2\|\nabla y\|_4^2
 &\leq C\delta^2(\N{\nabla z}\N{\nabla y})^{1/2}
                    (\N{\Delta z}\N{\Delta y})^{3/2}\\
 &\leq C\delta^{1/2}\sqrt{E(z)E(y)}\N{\Delta z}\N{\Delta y}\\
 &\leq C\delta^{-1/2}\{E(z)Q(y)+E(y)Q(z)\}.
\end{align*}
This proves \eqref{introproduct}. Placing $b$ and its derivatives
in $L^\infty$ in the same expansion proves \eqref{smoothproduct}.
\end{proof}

The parameter power in \eqref{introproduct} is sharp at the level
of these norms. Indeed, choose a nonzero compactly supported,
mean-zero smooth field $\phi$ and put
$z_\delta(x)=\phi((x-x_*)/\sqrt\delta)$, periodized on $\T^3$.
For small $\delta$, exact scaling gives
\begin{equation}\label{productsharp}
 E(z_\delta)\asymp\delta^{3/2},\quad
 Q(z_\delta)\asymp\delta^{1/2},\quad
 \N{\W(z_\delta\otimes z_\delta)}^2\asymp\delta^{3/2}.
\end{equation}
Consequently the quotient by $E(z_\delta)Q(z_\delta)$ has size
$\delta^{-1/2}$. The nonlinear construction in
Section~\ref{sec:background} realizes this concentration factor
in the relaxation dynamics.

\section{Uniform existence and the refined error}\label{sec:upper}
\subsection{A uniform interval at critical preparation}
Let $v=u^{\eps,\delta}-u$, $\theta=p^{\eps,\delta}-p$, and
$R=\A(U^{\eps,\delta}-U)$. The error equations are
\begin{equation}\label{error}
\left\{\begin{aligned}
 \eps\theta_t+\Div v&=-\eps p_t,\\
 v_t+\Div R+\nabla\theta&=0,\\
 \delta R_t+\nabla v
       &=\A B_u(v)+\A(v\otimes v)-R-\delta\A U_t.
\end{aligned}\right.
\end{equation}
Both $v$ and $\theta$ retain zero means. Introduce
\begin{equation}\label{lift}
 b=-\eps\nabla\Delta^{-1}p_t,
 \qquad\Div b=-\eps p_t,\qquad c=v-b.
\end{equation}
The triple $(\theta,c,R)$ satisfies \eqref{forced} with
$f=-b_t$ and
\begin{equation}\label{shiftforce}
 \A F=\A B_{u+b}(c)+\A(c\otimes c)+H,
 \quad H=\A(B_u(b)+b\otimes b-\nabla b-\delta U_t).
\end{equation}
The smooth background bounds imply
\begin{align}\label{liftbound}
 \sup_{t\leq T}E(b)+\int_0^TQ(b)\dd t&\leq C_T\delta^2,
 \qquad\|u+b\|_{L^\infty W^{2,\infty}}\leq C_T,\notag\\
 \int_0^T(\N{\W f}^2+\N{\W H}^2)\dd t&\leq C_T\delta^2.
\end{align}
Write $J_\delta=I_\delta+\delta^2$. Lemmas~\ref{linearlemma}
and \ref{product} yield
\begin{equation}\label{fullenergy}
 \mathcal E_c'+c_KD_c
 \leq C_T\mathcal E_c+C_K\delta^{-1/2}\mathcal E_cD_c
                       +C_K(\N{\W f}^2+\N{\W H}^2),
\end{equation}
with $\mathcal E_c(0)\leq C J_\delta$.
Choose $L$ larger than twice the Gronwall constant obtained after
absorption. On an interval where $\mathcal E_c\leq L J_\delta$,
the nonlinear coefficient is at most
$C_KL(m_T+\delta_T^{3/2})$. Choose first $m_T$ and then
$\delta_T$ so that this is at most $c_K/2$.
Gronwall and \eqref{liftbound} give
\begin{equation}\label{fullbound}
 \sup_{t\leq T}\mathcal E_c(t)+\int_0^TD_c(t)\dd t
                                      \leq C_T J_\delta,
\end{equation}
which closes the continuity argument. Adding back $b$ gives the
full-error part of \eqref{fullandlinear}.

For each fixed parameter pair, \eqref{relax} is a semilinear
symmetric-hyperbolic system with constant principal matrices,
and local smooth solutions exist by \citep{Kato}.
Estimate \eqref{fullbound} controls the velocity in $H^2$, hence
in $L^\infty$, for that pair. The tame estimate for the quadratic
source gives, for each integer $m\geq3$,
\[
 \mathcal H_m'\leq C_{\eps,\delta}
            (1+\|u^{\eps,\delta}\|_\infty)\mathcal H_m.
\]
It continues every higher Sobolev norm to $T$. The inactive tensor
is recovered from its linear relaxation equation and its smooth
initial value.

For the complete linear response, $d=a-b$ satisfies the same
homogeneous acoustic constraint, with $f=-b_t$ and
\[
 \A F=\A B_u(d)+\A(B_u(b)-\nabla b-\delta U_t).
\]
The linear estimate and Gronwall give the remaining part of
\eqref{fullandlinear}. In particular,
\begin{equation}\label{vEQ}
 \sup_{t\leq T}E(v)+\int_0^TQ(v)\dd t\leq C_T J_\delta.
\end{equation}

\subsection{Separating initial response and consistency forcing}
Split the corrector as $a=a_i+a_f$, and split its pressure and
tensor components in the same way. The subscript $i$ denotes
the homogeneous linear response with the entire initial
discrepancy and with both consistency forcings deleted.
The subscript $f$ denotes the response with zero initial data
and the forcings in \eqref{corrector} retained.
\begin{lemma}\label{splitlinear}
The two velocity responses satisfy
\begin{equation}\label{splitbounds}
 \sup_{t\leq T}E(a_i)+\int_0^TQ(a_i)\dd t\leq C_T I_\delta,
 \qquad \|a_f\|_{L^\infty H^4}\leq C_T\delta.
\end{equation}
Consequently $\|a_f\|_{L^\infty W^{2,\infty}}\leq C_T\delta$.
\end{lemma}
\begin{proof}
For the homogeneous response, apply Lemma~\ref{linearlemma}
with $f=0$, $F=B_u(a_i)$, and use the smooth multiplier bound.
The initial energy is exactly $I_\delta$.

For the forced response, set $d_f=a_f-b$. Its acoustic constraint
is homogeneous and its sources are $f=-b_t$ and
$\A B_u(d_f)+\A(B_u(b)-\nabla b-\delta U_t)$.
Differentiate up to order four and use the basic symmetric energy
\[
 H_f=\eps\|\pi_f\|_{H^4}^2+\|d_f\|_{H^4}^2
                                  +\delta\|\A S_f\|_{H^4}^2.
\]
All principal terms cancel. The damping absorbs the tensor pairing
with $B_u(d_f)$, leaving at most $C_T\|d_f\|_{H^4}^2$.
The remaining source terms have squared $L^2(0,T;H^4)$ norm
$O(\delta^2)$ under \eqref{limitnorms}. Initially
$d_f=-b(0)$ and $H_f(0)=O(\delta^2)$.
Thus $H_f'+\|\A S_f\|_{H^4}^2\leq C_TH_f+g_f$ with
$\int_0^Tg_f\leq C_T\delta^2$. Gronwall gives
$\|a_f\|_{L^\infty H^4}\leq C_T\delta$.
The embedding $H^4(\T^3)\hookrightarrow W^{2,\infty}(\T^3)$
proves the last assertion.
\end{proof}

\subsection{The nonlinear error}
The remainder has zero initial data and solves
\begin{equation}\label{remsystem}
 \eps r_t+\Div w=0,\quad w_t+\Div Z+\nabla r=0,\quad
 \delta Z_t+\nabla w=\A B_u(w)+\A(v\otimes v)-Z.
\end{equation}
First regard $v\otimes v$ as a known source after constructing
the full solution. Lemma~\ref{linearlemma} gives
\[
 \mathcal E_w'+cD_w\leq C_T\mathcal E_w
                                  +C\delta^{-1/2}E(v)Q(v).
\]
Using \eqref{vEQ} yields the preliminary bound
\begin{equation}\label{coarserem}
 \sup_{t\leq T}\mathcal E_w+\int_0^TD_w\dd t
                                  \leq C_T\delta^{-1/2}J_\delta^2.
\end{equation}
In particular $\delta^{-1/2}\sup\mathcal E_w
\leq C_T(m_T+\delta_T^{3/2})^2$.

To distinguish the two forcing scales, expand
$v=a_i+a_f+w$. Put $E_i=E(a_i)$ and $Q_i=Q(a_i)$.
Lemma~\ref{product}, its homogeneous smooth multiplier bound,
and \eqref{splitbounds} imply
\begin{align}\label{refinedproducts}
 \N{\W(v\otimes v)}^2\leq C_T\bigl[
 &\delta^{-1/2}\{E_iQ_i+E_iQ(w)+E(w)Q_i+E(w)Q(w)\}\notag\\
 &+\delta^2E_i+\delta^2E(w)+\delta^4\bigr].
\end{align}
Decrease $m_T,\delta_T$ if needed. The terms multiplying $Q(w)$
are absorbed into $D_w$, using \eqref{splitbounds} and
\eqref{coarserem}. The resulting inequality is
\begin{equation}\label{refinedenergy}
 \mathcal E_w'+cD_w
 \leq C_T(1+\delta^{-1/2}Q_i)\mathcal E_w
       +C_T(\delta^{-1/2}E_iQ_i+\delta^2E_i+\delta^4).
\end{equation}
Its Gronwall coefficient has uniformly bounded integral because
$\delta^{-1/2}\int_0^TQ_i\leq C_Tm_T$.
The source integral is bounded by
\[
 C_T(\delta^{-1/2}I_\delta^2+\delta^2I_\delta+\delta^4)
       \leq C_T(\delta^{-1/2}I_\delta^2+\delta^4).
\]
The last inequality follows from Young's inequality and
$\delta\leq1$. Gronwall and integration of
\eqref{refinedenergy} prove \eqref{remainderenergy}.
For $0\leq s\leq2$, the Fourier weight inequality
\begin{equation}\label{weightedHs}
 \|f\|_{H^s(\T^3)}\leq C_s\delta^{-s/2}\|\W f\|_2
\end{equation}
gives \eqref{upperrates}, completing Theorem~\ref{upper}.

\subsection{Global decay at critical energy}\label{sec:global}
For the zero background, write
$X=(p^{\eps,\delta},u^{\eps,\delta},\A U^{\eps,\delta})$.
There are no consistency forcings and $B_u=0$. The stronger
linear estimate \eqref{energyfzero} gives
\begin{equation}\label{globaldifferential}
 \mathcal E_X'+c_KD_X
                 \leq C_K\delta^{-1/2}\mathcal E_XD_X.
\end{equation}
If $I_\delta\leq m_\infty\sqrt\delta$ with $m_\infty$ small,
continuity and energy equivalence keep the coefficient on the
right below $c_K/2$ for all times of existence. Hence
\[
 \mathcal E_X'+\tfrac12c_KD_X\leq0.
\]
The gap \eqref{gap} gives a number $\gamma_0>0$, depending only
on $K$, such that
\begin{equation}\label{globalweighted}
 e^{\gamma_0t}\mathcal E_X(t)
    +c\int_0^te^{\gamma_0s}D_X(s)\dd s\leq C I_\delta
\end{equation}
after choosing $\gamma_0$ below half the gap constant. The
continuation argument from Section~\ref{sec:upper} now applies
on every finite interval, proving global smoothness.

The complete linear response is homogeneous, so the same
weighted estimate holds for $X_{\rm lin}$. For its remainder,
the only source is $u^{\eps,\delta}\otimes u^{\eps,\delta}$:
\begin{equation}\label{globalremsource}
 \mathcal E_w'+cD_w
       \leq C\delta^{-1/2}E(u^{\eps,\delta})Q(u^{\eps,\delta}).
\end{equation}
Choose $0<\gamma<\gamma_0$ also below half the remainder gap.
Multiplying by $e^{\gamma t}$ and using
\eqref{globalweighted} gives
\[
 \int_0^\infty e^{\gamma t}\delta^{-1/2}
          E(u^{\eps,\delta})Q(u^{\eps,\delta})\dd t
                                      \leq C\delta^{-1/2}I_\delta^2.
\]
The remainder has zero initial data. Integration of
\eqref{globalremsource}, with part of its dissipation used to
absorb the exponential weight, proves \eqref{globalrem}.
Together with the estimates for the full and linear solutions,
this proves \eqref{globalfull}--\eqref{globalrem}.

\subsection{Parameter-uniform nonlinear stability}
To establish \eqref{globalstability}, write
$d=u^{(1)}-u^{(2)}$ and use the pressure and active-tensor
differences for the other components of $\Delta X$.
Their acoustic constraint is homogeneous, and the tensor source is
\[
 u^{(1)}\otimes u^{(1)}-u^{(2)}\otimes u^{(2)}
     =d\otimes u^{(1)}+u^{(2)}\otimes d.
\]
Let $E_j=E(u^{(j)})$ and $Q_j=Q(u^{(j)})$. The product estimate
and \eqref{energyfzero} give
\begin{equation}\label{differencenergy}
 \mathcal E_{\Delta}'+cD_{\Delta}
 \leq C\delta^{-1/2}(E_1+E_2)Q(d)
       +C\delta^{-1/2}(Q_1+Q_2)\mathcal E_{\Delta}.
\end{equation}
By \eqref{globalweighted}, the coefficient of $Q(d)$ is bounded
by $C m_\infty$. Decrease $m_\infty$ so that this term is
absorbed. Also
\[
 \int_0^\infty C\delta^{-1/2}(Q_1+Q_2)\dd t
       \leq C\delta^{-1/2}(I_\delta^{(1)}+I_\delta^{(2)})
       \leq C m_\infty.
\]
Use part of the gap \eqref{gap} to absorb a common exponential
weight. Weighted Gronwall then bounds
$e^{\gamma t}\mathcal E_{\Delta}(t)$ by a fixed multiple of its
initial value. Integration of \eqref{differencenergy} gives the
same bound for the weighted dissipation integral, proving
\eqref{globalstability}. Thus the global solution map is
Lipschitz in the weighted norm with constants independent of
the relaxation parameters and of time.

\section{Linear response about an exact relaxation solution}\label{sec:calibration}
Let $(p_\delta^\circ,u_\delta^\circ,U_\delta^\circ)$ be the
relaxation solution with the background initial triple
$\mathfrak d_0=(p(0),u(0),U(0))$. It is common to all inputs.
The reference linear response $(\widetilde\pi,\widetilde a,
\widetilde S)$ is defined in \eqref{calibratedsystem}.
For the difference from the exact reference, put
\[
 \widetilde X=(p^{\eps,\delta}-p_\delta^\circ,
              u^{\eps,\delta}-u_\delta^\circ,
              \A(U^{\eps,\delta}-U_\delta^\circ)),\quad
 \widetilde X_{\rm lin}=(\widetilde\pi,\widetilde a,\A\widetilde S),
 \quad(\widetilde r,\widetilde w,\widetilde Z)
                              =\widetilde X-\widetilde X_{\rm lin}.
\]
\begin{proposition}\label{calibratedbound}
For small $\delta$, the common exact reference satisfies
\begin{equation}\label{referencevelocity}
 \sup_{t\leq T}\bigl\{\|u_\delta^\circ-u\|_{H^8}
   +\sqrt\eps\|p_\delta^\circ-p\|_{H^8}
   +\sqrt\delta\|\A(U_\delta^\circ-U)\|_{H^8}\bigr\}
                                              \leq C_T\delta.
\end{equation}
After decreasing $m_T,\delta_T$ if needed, data satisfying
\eqref{criticalprep} obey
\begin{align}\label{calibratedenergies}
 \sup_{t\leq T}\{P_\delta[\widetilde X]
                    +P_\delta[\widetilde X_{\rm lin}]\}
 +\int_0^T\{D_\delta[\widetilde X]
                    +D_\delta[\widetilde X_{\rm lin}]\}\dd t
                                      &\leq C_T I_\delta,\notag\\
 \sup_{t\leq T}P_\delta[\widetilde r,\widetilde w,\widetilde Z]
       +\int_0^TD_\delta[\widetilde r,\widetilde w,\widetilde Z]\dd t
                                      &\leq C_T\delta^{-1/2}I_\delta^2.
\end{align}
Consequently,
\begin{equation}\label{calibratedrates}
 \|\widetilde w\|_{L^\infty H^s}
       \leq C_{T,s}\delta^{-1/4-s/2}I_\delta,\qquad
 \|\widetilde r\|_{L^\infty H^s}
       \leq C_{T,s}\delta^{-3/4-s/2}I_\delta,
 \quad0\leq s\leq2.
\end{equation}
\end{proposition}
\begin{proof}
Theorem~\ref{upper} with $I_\delta=0$ gives the exact reference
on $[0,T]$. To prove \eqref{referencevelocity}, use the lift
$b$ from \eqref{lift} in its error relative to $(p,u,U)$.
At spatial order eight, the basic symmetric energy $H_8$ for
the lifted triple has initial value $O(\delta^2)$ and satisfies
\[
 H_8'\leq C_TH_8+C_TH_8^2+C_T\delta^2.
\]
The principal terms cancel. The linear terms follow from the smooth background multiplier
and the algebra bounds for the lift. The quadratic term follows from the
$H^8$ algebra estimate, and the last from the consistency sources.
The bounds \eqref{limitnorms} control all these sources at this
order. Riccati comparison on the fixed interval gives
$\sup H_8\leq C_T\delta^2$ for small $\delta$.
Adding back $b$ proves \eqref{referencevelocity}. In particular,
$u_\delta^\circ$ is uniformly bounded in $W^{6,\infty}$.

Subtracting two exact relaxation systems gives a homogeneous
acoustic constraint. With $\widetilde v=u^{\eps,\delta}-u_\delta^\circ$,
the tensor source is
$B_{u_\delta^\circ}(\widetilde v)
       +\widetilde v\otimes\widetilde v$.
The compensated energy thus satisfies
\[
 \widetilde{\mathcal E}'+c\widetilde D
 \leq C_T\widetilde{\mathcal E}
       +C\delta^{-1/2}\widetilde{\mathcal E}\widetilde D,
 \qquad\widetilde{\mathcal E}(0)\leq C I_\delta.
\]
The critical smallness condition absorbs the nonlinear term,
and Gronwall gives the full-reference part of
\eqref{calibratedenergies}. The same argument without the
quadratic source gives the reference linear bound.

The reference remainder has zero initial data and the source
$B_{u_\delta^\circ}(\widetilde w)
       +\widetilde v\otimes\widetilde v$.
Its energy is bounded by
\[
 C_T\int_0^T\|\W(\widetilde v\otimes\widetilde v)\|_2^2\dd t
 \leq C_T\delta^{-1/2}
        \sup_{t\leq T}E(\widetilde v)\int_0^TQ(\widetilde v)\dd t
 \leq C_T\delta^{-1/2}I_\delta^2.
\]
The Fourier inequality \eqref{weightedHs} proves
\eqref{calibratedrates}.
\end{proof}

\section{A fixed-scale nonlinear response}\label{sec:profile}
All norms in this section are on $\R^3$.
Choose $\chi\in C_c^\infty(\R^3)$ equal to one on $B_1$ and
supported in $B_2$. Define
\begin{equation}\label{Phi}
 A(y)=\left(0,y_1^2\chi(y),
          [\tfrac12(y_1^2+y_2^2)+y_2y_3]\chi(y)\right),
 \qquad\Phi=\Curl A.
\end{equation}
The profile is smooth, compactly supported and solenoidal.
Its integral vanishes, since
$\int\Phi_i=\int\Div(y_i\Phi)=0$.
On $B_1$ one has
\begin{equation}\label{localPhi}
 \Phi=(y_2+y_3,-y_1,2y_1).
\end{equation}
For
\begin{equation}\label{GH}
 G=\Div(\Phi\otimes\Phi),\qquad H=\Div G,
\end{equation}
direct calculation on $B_1$ gives
\begin{equation}\label{GHlocal}
 G=(y_1,-y_2-y_3,2y_2+2y_3),\qquad H=2.
\end{equation}
Thus $G,H$ are nonzero, and $\nabla H$ is nonzero because $H$
is a nonzero compactly supported function.

Let $L_\lambda$ generate the constant-coefficient linear system
\begin{equation}\label{rescaled}
 \lambda P_\tau+\Div V=0,\quad
 V_\tau+\Div S+\nabla P=0,\quad
 S_\tau+\nabla V=-S.
\end{equation}
Its semigroup $T_\lambda(\tau)$ is contractive for the weighted
energy $\lambda\|P\|_{H^m}^2+\|V\|_{H^m}^2+\|S\|_{H^m}^2$.
Define the leading solution
\[
 X^0=(P^0,V^0,S^0)=T_\lambda(\tau)(0,\Phi,-\nabla\Phi).
\]
The longitudinal block gives $P^0=0$ and $\Div V^0=0$.
The first nonlinear response $Y_\lambda=(P_2,V_2,S_2)$ has
zero initial data and solves
\begin{equation}\label{profileeq}
 \lambda(P_2)_\tau+\Div V_2=0,\quad
 (V_2)_\tau+\Div S_2+\nabla P_2=0,\quad
 (S_2)_\tau+\nabla V_2=-S_2+V^0\otimes V^0.
\end{equation}
Equivalently, for $N(P,V,S)=(0,0,V\otimes V)$,
\begin{equation}\label{Yduhamel}
 Y_\lambda(\tau)=\int_0^\tau
                  T_\lambda(\tau-s)N(X^0(s))\dd s.
\end{equation}
For any compactly supported solenoidal profile $\Psi$, write
$X^0[\Psi]$ and $Y_\lambda[\Psi]$ for these constructions with
$\Phi$ replaced by $\Psi$. The first map is linear and the
second is quadratic.

\begin{lemma}[Simultaneous nonzero response]\label{nonzero}
There are $\tau_*,c_*>0$ such that, uniformly for $\lambda\in K$,
\begin{equation}\label{nonzerobound}
 \|V_2(\tau_*)\|_2\geq c_*,\quad
 \|P_2(\tau_*)\|_2\geq c_*,\quad
 \|\nabla P_2(\tau_*)\|_2\geq c_*.
\end{equation}
\end{lemma}
\begin{proof}
Differentiating \eqref{profileeq} at zero gives
\begin{equation}\label{jets}
 (S_2)_\tau(0)=\Phi\otimes\Phi,\quad
 V_2(0)=(V_2)_\tau(0)=0,\quad (V_2)_{\tau\tau}(0)=-G,
\end{equation}
and
\begin{equation}\label{pressurejets}
 P_2(0)=(P_2)_\tau(0)=(P_2)_{\tau\tau}(0)=0,
 \qquad(P_2)_{\tau\tau\tau}(0)=H/\lambda.
\end{equation}
Spatially differentiated symmetric energies at order six give
uniform bounds for the required time derivatives. Consequently,
for small positive $\tau$,
\begin{align}\label{profiletaylor}
 \|V_2(\tau)+\tfrac12\tau^2G\|_2&\leq C\tau^3,\notag\\
 \|P_2(\tau)-\tfrac1{6\lambda}\tau^3H\|_{H^1}&\leq C\tau^4.
\end{align}
The constants are uniform on $K$. The three leading norms are
positive by \eqref{GHlocal} and compact support. Choose one
$0<\tau_*<1/4$ so that each Taylor error is less than half its
leading norm, using $\lambda\leq\lambda_+$.
\end{proof}

\begin{lemma}[Support and fractional nonvanishing]\label{profilecompact}
On any fixed interval $[0,\tau_1]$, $X^0,Y_\lambda$ are supported
in $B_{2+c_K\tau}$, where
\begin{equation}\label{speed}
 c_K=\sup_{\lambda\in K}\sqrt{1+\lambda^{-1}}.
\end{equation}
At $\tau_*$ the homogeneous Sobolev norms of both $V_2$ and
$P_2$ are bounded below by positive constants, uniformly for
$\lambda\in K$ and $0\leq s\leq2$; at $s=0$ use $L^2$.
\end{lemma}
\begin{proof}
The longitudinal principal symbol has eigenvalues
$0,\pm\sqrt{1+\lambda^{-1}}$, its transverse blocks have
$\pm1$, and the inactive tensor has speed zero. The exterior-cone
symmetric energy has nonpositive boundary flux at speed $c_K$.
The damping contributes a bounded multiple of the exterior
energy, so zero exterior initial energy stays zero. This gives
the support of $X^0$. The source of $Y_\lambda$ is supported in
the same cone, which proves its support statement.

The two profiles at $\tau_*$ are nonzero by
Lemma~\ref{nonzero}. A compactly supported nonzero smooth
function has positive $\dot H^s$ norm for every $s\geq0$.
The profiles depend continuously on $\lambda$ in every fixed
Sobolev norm. Compact support and uniform smoothness give
continuity also in $s\in[0,2]$. The minimum on this compact
parameter set is therefore positive.
\end{proof}

\section{Concentration about an arbitrary smooth flow}\label{sec:background}
\subsection{Uniform tools on the expanding torus}
Put $h=\sqrt\delta$, $L=h^{-1}$, and
$\T_L^3=\R^3/(L\mathbb Z)^3$. We use unnormalized Lebesgue
measure and the Sobolev norm
\begin{equation}\label{largeHs}
 \|F\|_{H^m(\T_L^3)}^2
 =L^3\sum_{k\in\mathbb Z^3}
       (1+|2\pi k/L|^2)^m|\widehat F_L(k)|^2,
 \quad \widehat F_L(k)=L^{-3}\int_{\T_L^3}
                         e^{-2\pi i k\cdot y/L}F(y)\dd y.
\end{equation}
\begin{lemma}\label{largealgebra}
For $L\geq1$ and integer $m>3/2$, the Sobolev algebra constant
on $\T_L^3$ is bounded independently of $L$. The mean-zero
Poisson operator
\[
 \mathcal P_L F=-\Delta_{\T_L^3}^{-1}\Div\Div F
\]
satisfies $\|\mathcal P_LF\|_{H^m}\leq C\|F\|_{H^m}$
uniformly in $L$. If $b$ is a smooth coefficient,
$\|B_b(V)\|_{H^m}\leq C_m\|b\|_{W^{m,\infty}}\|V\|_{H^m}$,
also with a uniform constant.
\end{lemma}
\begin{proof}
In the Fourier algebra estimate, Cauchy--Schwarz controls the
unweighted coefficient sum through
\[
 L^{-3}\sum_{k\in\mathbb Z^3}(1+|2\pi k/L|^2)^{-m}\leq C_m,
 \qquad L\geq1.
\]
Comparison with unit cubes in frequency space gives the bound
because $m>3/2$. The weighted convolution inequality then gives
the algebra property. The Poisson multiplier at nonzero
frequency is a contraction up to a dimensional tensor factor,
and it is set to zero at frequency zero. The final estimate
follows by Leibniz's formula, placing all coefficient derivatives
in $L^\infty$.
\end{proof}

\subsection{Matched data and their energy}
Fix the scale \eqref{rhoscale}, and write
\begin{equation}\label{amplitudes}
 A_\delta=\rho_\delta^{1/2}\delta^{-3/4},\quad
 \eta_\delta=h A_\delta=\rho_\delta^{1/2}\delta^{-1/4},\quad
 k_\delta=\delta^{3/2}/A_\delta.
\end{equation}
Translate the origin to $x_*$ and use $y=(x-x_*)/h$,
$\tau=t/\delta$. Let
$\bar u_\delta(\tau,y)=u(\delta\tau,x_*+hy)$,
and use the same bar notation for background derivatives.
Periodize $\Phi$ on $\T_L^3$. Because
$p(0)=\mathcal P_1(u(0)\otimes u(0))$, the normalized initial
discrepancy corresponding to \eqref{packetdata} is exactly
\begin{equation}\label{normalizeddata}
 \begin{aligned}
 V(0)&=\Phi,\\
 S(0)&=-\nabla\Phi+h B_{\bar u_\delta(0)}(\Phi)
                                      +\eta_\delta\Phi\otimes\Phi,\\
 P(0)&=h\mathcal P_L B_{\bar u_\delta(0)}(\Phi)
                                  +\eta_\delta\mathcal P_L(\Phi\otimes\Phi).
 \end{aligned}
\end{equation}
Here the normalization is
\begin{equation}\label{physicalscaling}
 v=A_\delta V,\qquad
 (\theta,U^{\eps,\delta}-U)=(A_\delta/h)(P,S).
\end{equation}
The full tensor is used in this construction.

Let $W_*=I-\Delta_y$. Exact scaling and
Lemma~\ref{largealgebra} give
\begin{align}\label{packetenergy}
 \|\W v_0\|_2^2&=\rho_\delta\|W_*\Phi\|_{L^2(\R^3)}^2,\notag\\
 \delta\|\W R_0\|_2^2&\leq C\rho_\delta
                                     (1+h^2+\eta_\delta^2),\notag\\
 \eps\|\W\theta_0\|_2^2&\leq C_K\rho_\delta
                                            (h^2+\eta_\delta^2).
\end{align}
The constants are independent of the scale and of $\delta$.
Projection reduces the tensor norm. Thus
$c\rho_\delta\leq I_\delta\leq C\rho_\delta$ when
$\eta_\delta\leq1$. Decrease $m_0$ so that this data set
satisfies \eqref{criticalprep}; Theorem~\ref{upper} then supplies
existence on $[0,T]$.
The matched velocity is divergence-free, and the Poisson and
constitutive relations also imply
$\Div\partial_tu^{\eps,\delta}(0)=0$.

\subsection{The uniform nonlinear expansion}
In the variables \eqref{physicalscaling}, the exact error
equations on $\T_L^3$ become
\begin{equation}\label{backgroundscaled}
 \left\{\begin{aligned}
  \lambda P_\tau+\Div V&=-\lambda k_\delta\overline{p_t},\\
  V_\tau+\Div S+\nabla P&=0,\\
  S_\tau+\nabla V&=-S+hB_{\bar u_\delta}(V)
                         +\eta_\delta V\otimes V
                         -k_\delta\overline{U_t}.
 \end{aligned}\right.
\end{equation}
The complete linear response has these same initial data and
forcing terms, with only $\eta_\delta V\otimes V$ deleted.
Its normalized triple is denoted by $X_{{\rm lin},\delta}$.

For $m=6$, background smoothness and \eqref{rhoscale} give
\begin{equation}\label{smallbackground}
 \|\bar u_\delta\|_{W^{m,\infty}(\T_L^3)}\leq C_T,
 \quad
 k_\delta(\|\overline{p_t}\|_{H^m(\T_L^3)}
           +\|\overline{U_t}\|_{H^m(\T_L^3)})
       \leq C_T\frac{\delta^{3/2}}{\sqrt{\rho_\delta}}
       \leq C_T h.
\end{equation}
Composition with $x_*+hy$ multiplies a spatial $L^2$
norm by $h^{-3/2}$, and each $y$ derivative adds a factor $h$.
The normalized initial triple in \eqref{normalizeddata} differs
from $(0,\Phi,-\nabla\Phi)$ by $O_{H^m}(h+\eta_\delta)$.

Let $X_L^0$ and $Y_{\lambda,L}$ be the solutions of
\eqref{rescaled} and \eqref{profileeq} on $\T_L^3$ with the
periodized profile data.
\begin{lemma}[Background-uniform profile expansion]\label{expansion}
Fix a finite $\tau_1>\tau_*$ and take $\delta\tau_1\leq T$.
There are $\eta_*,h_*,C>0$
such that, whenever $\eta_\delta\leq\eta_*$ and $h\leq h_*$,
the normalized solution exists on $[0,\tau_1]$ and
\begin{equation}\label{expansionbound}
 \sup_{\tau\leq\tau_1}
 \left\|\frac{X_\delta-X_{{\rm lin},\delta}}{\eta_\delta}
                         -Y_{\lambda,L}\right\|_{H^6(\T_L^3)}
                       \leq C(\eta_\delta+h).
\end{equation}
All constants are independent of $L,\rho_\delta$ and
$\lambda\in K$. The same expansion holds with $\Phi$ replaced
by any smooth solenoidal profile supported in a fixed ball;
the constants are uniform on bounded $H^8$ sets of such profiles.
\end{lemma}
\begin{proof}
The symmetric $H^m$ energy $\mathfrak H_m$ of
\eqref{backgroundscaled} is weighted by $\lambda,1,1$.
The constant principal terms cancel. Using
Lemma~\ref{largealgebra}, \eqref{smallbackground}, and half of
the tensor damping to bound the quadratic source yields
\[
 \mathfrak H_m'+\tfrac12\|S\|_{H^m}^2
       \leq C h(1+\mathfrak H_m)+C\eta_\delta^2\mathfrak H_m^2.
\]
The initial energy is uniformly bounded. Riccati comparison
gives a uniform bound on $[0,\tau_1]$ when $\eta_*,h_*$ are
small. The semilinear continuation argument gives smooth solutions.
The same bound holds for the normalized linear response.

Let $T_{\delta,\lambda}(\tau,s)$ be the evolution operator
generated by $L_\lambda+h(0,0,B_{\bar u_\delta}(V))$.
The smooth coefficient estimate in Lemma~\ref{largealgebra}
gives
\begin{equation}\label{evolutionbounds}
 \|T_{\delta,\lambda}(\tau,s)\|_{H^m\to H^m}\leq C,
 \qquad
 \|T_{\delta,\lambda}(\tau,s)-T_\lambda(\tau-s)\|_{H^m\to H^m}
                                                   \leq C h
\end{equation}
for $0\leq s\leq\tau\leq\tau_1$. The second inequality follows
by variation of constants, since the perturbation is a bounded
zero-order operator of norm $O(h)$.

Duhamel's formula, the initial-data bound and
\eqref{smallbackground} imply
\begin{equation}\label{leadingclose}
 \sup_{\tau\leq\tau_1}
  \{\|X_\delta-X_L^0\|_{H^m}
          +\|X_{{\rm lin},\delta}-X_L^0\|_{H^m}\}
                                      \leq C(\eta_\delta+h).
\end{equation}
The nonlinear and linear triples have identical initial values
and affine forcings, so their exact difference is
\[
 X_\delta(\tau)-X_{{\rm lin},\delta}(\tau)
   =\eta_\delta\int_0^\tau
          T_{\delta,\lambda}(\tau,s)N(X_\delta(s))\dd s.
\]
Subtract the analogue of \eqref{Yduhamel} on $\T_L^3$.
The operator difference is $O(h)$ by \eqref{evolutionbounds},
and $N(X_\delta)-N(X_L^0)=O_{H^m}(\eta_\delta+h)$ by
\eqref{leadingclose} and the uniform algebra estimate.
This proves \eqref{expansionbound} at $m=6$.
The estimates use an $H^7$ profile bound for the $H^6$ initial
triple and Sobolev products. A fixed support and a bounded $H^8$
norm therefore make them uniform for the stated profile class.
\end{proof}

\begin{corollary}[Reference expansion at every positive radius]
\label{calibratedexpansion}
Use the exact reference and response \eqref{calibratedsystem},
and let the radius satisfy \eqref{affinescale}. For the same
matched profile data, the initial energy bounds \eqref{packetenergy}
remain valid at every positive radius. Write $\widetilde X_\delta$ for the
normalized difference from the exact reference and
$\widetilde X_{{\rm lin},\delta}$ for its reference linear response.
Then
\begin{equation}\label{calibratedprofile}
 \sup_{\tau\leq\tau_1}
 \left\|\frac{\widetilde X_\delta
                       -\widetilde X_{{\rm lin},\delta}}{\eta_\delta}
                   -Y_{\lambda,L}\right\|_{H^6(\T_L^3)}
                               \leq C(\eta_\delta+h).
\end{equation}
The uniform profile-class statement of Lemma~\ref{expansion}
also holds here.
\end{corollary}
\begin{proof}
The reference has exactly the same initial background triple,
so \eqref{normalizeddata} is unchanged. Subtracting the exact
relaxation equations gives \eqref{backgroundscaled} with both
affine consistency forcings zero and with the background velocity
replaced by the rescaled $u_\delta^\circ$. Proposition~\ref{calibratedbound}
provides its uniform $W^{6,\infty}$ bound. The perturbation
operator still has norm $O(h)$. The proof of
Lemma~\ref{expansion} therefore gives \eqref{calibratedprofile}
for every positive radius.
\end{proof}

\subsection{Sobolev scaling and matching lower bounds}
By Lemma~\ref{profilecompact}, the support radius of $X^0$ and
$Y_\lambda$ on $[0,\tau_1]$ is at most $2+c_K\tau_1$.
For sufficiently large $L$, their copies do not meet. Their
periodizations are therefore exactly $X_L^0$ and $Y_{\lambda,L}$.
The full nonlinear error is estimated globally on $\T_L^3$
by Lemma~\ref{expansion}.

For a fixed smooth compactly supported $F$ on $\R^3$, let
$\mathcal T_hF$ be the periodization of $F((x-x_*)/h)$.
Its Fourier coefficients are
$h^3e^{-2\pi i k\cdot x_*}\widehat F(2\pi hk)$, where
$\widehat F(\zeta)=\int e^{-i\zeta\cdot y}F(y)\dd y$.
Thus, with this Fourier convention,
\begin{equation}\label{fractionalscaling}
 h^{s-3/2}\|\mathcal T_hF\|_{H^s(\T^3)}
       \longrightarrow\|F\|_{\dot H^s(\R^3)},
 \qquad0\leq s\leq2.
\end{equation}
This follows from the Riemann sum with summand
$(h^2+|2\pi hk|^2)^s|\widehat F(2\pi hk)|^2$.
For the profile family the limit is uniform on
$K\times[0,2]$: compact support gives uniform Fourier decay,
and a low-frequency ball and a high-frequency tail can first be
made uniformly small.

For every periodic error $E$ on $\T_L^3$, exact Fourier scaling
also gives
\begin{equation}\label{errorscaling}
 \|E((\cdot-x_*)/h)\|_{H^s(\T^3)}
       \leq h^{3/2-s}\|E\|_{H^s(\T_L^3)},\qquad0\leq s\leq2.
\end{equation}
Apply these formulas to
$D_\delta=X_\delta-X_{{\rm lin},\delta}$ at $\tau_*$.
Lemma~\ref{expansion} gives
$D_\delta/\eta_\delta=Y_{\lambda,L}+E_\delta$ with
$\|E_\delta\|_{H^6}\leq C(\eta_\delta+h)$.
Lemma~\ref{profilecompact} and \eqref{fractionalscaling}
give a common positive lower bound for the normalized leading
velocity and pressure norms. Choose $m_0$ so that
$\eta_\delta\leq\sqrt{m_0}$ makes the error less than one
quarter of this bound, and then choose $\delta_0$ for the
$h$ error and the Riemann-sum error.

The physical velocity remainder is $A_\delta D_V$ and its
pressure remainder is $(A_\delta/h)D_P$. Since
\[
 A_\delta\eta_\delta h^{3/2-s}
       =\rho_\delta\delta^{-1/4-s/2},\qquad
 (A_\delta/h)\eta_\delta h^{3/2-s}
       =\rho_\delta\delta^{-3/4-s/2},
\]
the lower bounds \eqref{lowerrates} follow. For small $\delta$,
$t_\delta=\delta\tau_*<T$. This completes Theorem~\ref{lower}.

When $\rho_\delta=o(\sqrt\delta)$, both $\eta_\delta,h$ tend
to zero, and the same argument gives the normalized limits
\begin{align}\label{sobolevlimits}
 \frac{\|w(\delta\tau_*)\|_{H^s}}
            {\rho_\delta\delta^{-1/4-s/2}}
       &\longrightarrow\|V_2(\tau_*)\|_{\dot H^s},\notag\\
 \frac{\|r(\delta\tau_*)\|_{H^s}}
            {\rho_\delta\delta^{-3/4-s/2}}
       &\longrightarrow\|P_2(\tau_*)\|_{\dot H^s}.
\end{align}
They are uniform for $\lambda\in K$ and $0\leq s\leq2$.
The limiting profiles are independent of the prescribed smooth
background and the packet centre.

\section{Initially disjoint packets and optimal affine prediction}\label{sec:affine}
The affine lower bound uses four matched data sets whose velocity
perturbations are $0,\Psi_1,\Psi_2,\Psi_1+\Psi_2$ at the
fixed scale. Their initial supports are chosen so that the
quadratic matching terms add exactly. A later mixed response
then detects the failure of affine superposition.

\subsection{A localized telegraph front}
For a solenoidal profile $\Psi$, the leading velocity
$V^0[\Psi]$ satisfies
\begin{equation}\label{telegraphvector}
 V_{\tau\tau}^0+V_\tau^0-\Delta V^0=0,
 \qquad V^0(0)=\Psi,\qquad V_\tau^0(0)=\Delta\Psi.
\end{equation}
It is independent of $\lambda$. We first construct a scalar
profile with a nonzero spatial derivative after unit propagation
time. Fix $\tau_1=11/10$.

\begin{lemma}\label{telegraphfront}
Choose $\psi\in C_c^\infty((-1,1))$ equal to $r^3$ near zero,
and let
\begin{equation}\label{scalarpulse}
 F_\sigma(s)=\sigma\psi((s-1)/\sigma),\qquad
 f_\sigma(s)=F_\sigma'(s)=\psi'((s-1)/\sigma).
\end{equation}
For sufficiently small fixed $\sigma>0$, the solution of
\begin{equation}\label{scalartelegraph}
 q_{\tau\tau}+q_\tau-q_{ss}=0,
 \qquad q(0,s)=f_\sigma(s),\quad
 q_\tau(0,s)=f_\sigma''(s)
\end{equation}
satisfies
\begin{equation}\label{frontderivative}
 q_s(1,0)=e^{-1/2}\{3\sigma^{-2}+O(\sigma^{-1})\}\ne0.
\end{equation}
\end{lemma}
\begin{proof}
Set $z=e^{\tau/2}q$. Then
$z_{\tau\tau}-z_{ss}=z/4$, with
$z(0)=f_\sigma$ and $z_\tau(0)=f_\sigma''+f_\sigma/2$.
D'Alembert's formula and Duhamel's formula give
\begin{align}\label{scalarDuhamel}
 z(\tau,s)&=z_{\rm fr}(\tau,s)
  +\frac18\int_0^\tau\int_{s-(\tau-a)}^{s+(\tau-a)}z(a,r)\dd r\dd a,\notag\\
 z_{\rm fr}(\tau,s)&=\tfrac12\{f_\sigma(s+\tau)+f_\sigma(s-\tau)\}
 +\tfrac12\{f_\sigma'(s+\tau)-f_\sigma'(s-\tau)\}\notag\\
 &\quad+\tfrac14\int_{s-\tau}^{s+\tau}f_\sigma(r)\dd r.
\end{align}
The free part is bounded by $C\sigma^{-1}$ for
$0\leq\tau\leq\tau_1$. If
$M=\sup_{\tau\leq\tau_1}\|z(\tau)\|_\infty$, then
$M\leq C\sigma^{-1}+\tau_1^2M/8$. Since $\tau_1^2/8<1$,
$M\leq C\sigma^{-1}$. Differentiating the integral term in
$s$ only evaluates $z$ at its two endpoints, and bounds its
derivative by $\tau_1 M/4=O(\sigma^{-1})$.

At $(\tau,s)=(1,0)$, all values at $s-\tau=-1$ vanish.
At $s+\tau=1$,
$f_\sigma(1)=f_\sigma'(1)=0$ and
$f_\sigma''(1)=6\sigma^{-2}$. Hence
$(z_{\rm fr})_s(1,0)=3\sigma^{-2}$.
Multiplication by $e^{-1/2}$ proves \eqref{frontderivative}.
\end{proof}

\subsection{Disjoint packets with nonzero mixed pressure}
Choose $\zeta\in C_c^\infty(B_{5/4})$ equal to one on
$B_{6/5}$. Take the fixed $\sigma$ in
Lemma~\ref{telegraphfront} also smaller than $1/20$ and define
\begin{equation}\label{separatedprofiles}
 \Psi_1=\Curl(0,0,-\zeta(y)F_\sigma(y_1)),\qquad
 \Psi_2=\Curl(0,0, \zeta(y)F_\sigma(y_2)).
\end{equation}
Both profiles are smooth, solenoidal and mean-zero. Their
supports lie, respectively, in
\[
 \{|y_1-1|\leq\sigma\}\cap B_{5/4},\qquad
 \{|y_2-1|\leq\sigma\}\cap B_{5/4}.
\]
These sets are disjoint because a point in their intersection
would have norm at least $\sqrt2(1-\sigma)>5/4$.
In particular,
\begin{equation}\label{initialcrosszero}
 \Psi_1\otimes\Psi_2=\Psi_2\otimes\Psi_1=0.
\end{equation}
Inside $B_{6/5}$ they equal $e_2f_\sigma(y_1)$ and
$e_1f_\sigma(y_2)$. Equation~\eqref{telegraphvector} has
propagation speed one. Its domain of dependence therefore gives,
near $(\tau,y)=(1,0)$,
\begin{equation}\label{localcrossvelocities}
 V_1^0(\tau,y)=e_2q(\tau,y_1),\qquad
 V_2^0(\tau,y)=e_1q(\tau,y_2),
 \quad V_j^0=V^0[\Psi_j].
\end{equation}
Consequently the mixed tensor source
\begin{equation}\label{mixedsource}
 F_{12}=V_1^0\otimes V_2^0+V_2^0\otimes V_1^0
\end{equation}
has a nonzero longitudinal part at that point:
\begin{equation}\label{mixedH}
 H_{12}(1,0):=\Div\Div F_{12}(1,0)=2q_s(1,0)^2>0.
\end{equation}

Define the zero-data mixed response
\begin{equation}\label{mixedY}
 Y_{12,\lambda}=Y_\lambda[\Psi_1+\Psi_2]
                       -Y_\lambda[\Psi_1]-Y_\lambda[\Psi_2]
                    =(P_{12},V_{12},S_{12}).
\end{equation}
It satisfies \eqref{profileeq} with source $F_{12}$.
\begin{lemma}\label{mixednonzero}
For $0\leq s\leq2$, the mixed velocity and pressure have
positive lower bounds
\begin{equation}\label{mixedprofilebound}
 \|V_{12}\|_{L^2(0,\tau_1;\dot H^s(\R^3))}\geq b_*,\qquad
 \|P_{12}\|_{L^2(0,\tau_1;\dot H^s(\R^3))}\geq b_*,
\end{equation}
uniformly on $K\times[0,2]$, with $L^2$ used at $s=0$.
\end{lemma}
\begin{proof}
Let $D=\Div\Div S_{12}$. The constraint and momentum equations
give $D=\lambda(P_{12})_{\tau\tau}-\Delta P_{12}$.
Taking two divergences of the tensor equation gives
$D_\tau-\lambda\Delta(P_{12})_\tau=-D+H_{12}$.
Thus
\begin{equation}\label{mixedpressureeq}
 \lambda(P_{12})_{\tau\tau\tau}
 +\lambda(P_{12})_{\tau\tau}
 -(1+\lambda)\Delta(P_{12})_\tau-\Delta P_{12}=H_{12}.
\end{equation}
By \eqref{mixedH}, $P_{12}$ is nonzero on $(0,\tau_1)$ for
every $\lambda\in K$. If $V_{12}$ were zero there, the
constraint and zero initial pressure would give $P_{12}=0$,
which is impossible.

The mixed profiles are smooth and supported in a common ball
on $[0,\tau_1]$ by finite propagation. They depend continuously
on $\lambda$ in every fixed Sobolev norm. Their positive
space-time homogeneous norms are continuous in
$(\lambda,s)\in K\times[0,2]$. Taking the positive minimum on
this compact set proves \eqref{mixedprofilebound}.
\end{proof}

\subsection{An exact parallelogram of matched initial states}
For $A\in\{0,1,2,12\}$ write
$\Psi_0=0$, $\Psi_{12}=\Psi_1+\Psi_2$ and form
\begin{equation}\label{fourdata}
 \begin{aligned}
 v_{0,A}&=A_\delta\Psi_A((x-x_*)/h),\qquad
 u_{0,A}=u(0)+v_{0,A},\\
 U_{0,A}&=u_{0,A}\otimes u_{0,A}-\nabla u_{0,A},\\
 p_{0,A}&=\mathcal P_1(u_{0,A}\otimes u_{0,A}).
 \end{aligned}
\end{equation}
The packets are periodized; $A_\delta,h,\eta_\delta$ are as
in \eqref{amplitudes}. After multiplying both fixed profiles
by a common positive factor, the four data sets
$\mathfrak d_A=(p_{0,A},u_{0,A},U_{0,A})$ belong to
$\mathfrak M_\delta(C_0\rho_\delta)$ for small $m_0,\delta_0$.
Indeed, the bounds \eqref{packetenergy} apply uniformly to this
finite family, and their coefficients tend to zero with that
fixed profile factor.
This rescaling multiplies the mixed response by the square of
the factor, preserving its nonzero lower bound.

Disjointness gives the exact identity in the entire initial
triple,
\begin{equation}\label{dataparallelogram}
 \mathfrak d_{12}-\mathfrak d_1-\mathfrak d_2+\mathfrak d_0=0.
\end{equation}
For the tensor, its mixed difference is
$v_{0,1}\otimes v_{0,2}+v_{0,2}\otimes v_{0,1}=0$.
The same cancellation holds for pressure because the Poisson
operator is linear on this tensor source. Thus
\eqref{dataparallelogram} includes the nonlocal matched pressure.

Let $p_A,u_A$ be the four relaxation solutions; the index $0$
denotes the solution starting from the background initial
triple. Their reference linear responses are denoted by
$\widetilde\pi_A,\widetilde a_A$. Their common exact reference
and homogeneous response equations give
\begin{equation}\label{linearparallelogram}
 \widetilde\pi_{12}-\widetilde\pi_1-\widetilde\pi_2
                    +\widetilde\pi_0=0,\qquad
 \widetilde a_{12}-\widetilde a_1-\widetilde a_2
                    +\widetilde a_0=0.
\end{equation}
The tensor responses satisfy the same identity.
Use the mixed differences
$\mathfrak D p=p_{12}-p_1-p_2+p_0$ and
$\mathfrak D u=u_{12}-u_1-u_2+u_0$.
Corollary~\ref{calibratedexpansion}, applied to all four
profiles, gives for the normalized differences from the exact reference
\begin{equation}\label{mixedexpansion}
 \frac{\widetilde X_{\delta,12}-\widetilde X_{\delta,1}
              -\widetilde X_{\delta,2}+\widetilde X_{\delta,0}}
                         {\eta_\delta}
       =Y_{12,\lambda,L}+E_\delta,\qquad
 \|E_\delta\|_{L^\infty(0,\tau_1;H^6(\T_L^3))}
                                     \leq C(\eta_\delta+h).
\end{equation}
Here $Y_{12,\lambda,L}$ is the periodization of
$Y_{12,\lambda}$ once the leading profile copies are disjoint.
The equality follows because \eqref{linearparallelogram}
cancels the reference linear responses in the mixed difference.

Apply \eqref{fractionalscaling} to the leading profile family,
now in $L^2(0,\tau_1;\dot H^s)$, and use
\eqref{errorscaling} for $E_\delta$. Smoothness, common support
and compactness of $K\times[0,2]$ make the Fourier-sum limit
uniform in time and parameters. Lemma~\ref{mixednonzero} then
gives, after choosing $m_0,\delta_0$ smaller,
\begin{align}\label{mixedphysicalbound}
 \|\mathfrak D u(\delta\,\cdot)\|_{L^2(0,\tau_1;H^s(\T^3))}
                    &\geq c_s\rho_\delta\delta^{-1/4-s/2},\notag\\
 \|\mathfrak D p(\delta\,\cdot)\|_{L^2(0,\tau_1;H^s(\T^3))}
                    &\geq c_s\rho_\delta\delta^{-3/4-s/2}.
\end{align}
The physical scale factors are exactly those in
Section~\ref{sec:background}. Passing from the scaled
$L^2(0,\tau_1)$ norm to $L^\infty(0,\delta\tau_1)$ costs
only the fixed factor $\tau_1^{-1/2}$.

\subsection{The affine lower bound and its matching upper bound}
Every affine predictor preserves \eqref{dataparallelogram}:
\[
 \mathcal F(\mathfrak d_{12})-\mathcal F(\mathfrak d_1)
          -\mathcal F(\mathfrak d_2)+\mathcal F(\mathfrak d_0)=0.
\]
Consequently, for $z=u,p$,
\begin{equation}\label{affinetriangle}
 \max_A\|z_A-\mathcal F(\mathfrak d_A)\|_{L^\infty(0,T;H^s)}
       \geq\tfrac14\|\mathfrak D z\|_{L^\infty(0,\delta\tau_1;H^s)}.
\end{equation}
Together with \eqref{mixedphysicalbound}, this proves the two
lower bounds in \eqref{minimaxrates} for every affine predictor
and hence for the infimum in \eqref{minimaxdef}.

For the upper bounds choose the reference predictors
\eqref{calibratedpredictors}. Their dependence on the entire
initial triple is affine, with a common exact reference.
Proposition~\ref{calibratedbound} gives
\begin{equation}\label{minimaxupperproof}
 \|u^{\mathfrak d}-\mathcal C_u^\delta(\mathfrak d)\|_{L^\infty H^s}
          \leq C_s\rho_\delta\delta^{-1/4-s/2},\qquad
 \|p^{\mathfrak d}-\mathcal C_p^\delta(\mathfrak d)\|_{L^\infty H^s}
          \leq C_s\rho_\delta\delta^{-3/4-s/2}.
\end{equation}
For radii $\rho_\delta\geq\delta^2$, Theorem~\ref{upper}
gives the same orders for $u+a,p+\pi$.
This proves the finite-interval assertions of Theorem~\ref{affineminimax}.

For the zero background, the common exact reference is zero.
Choose $m_0$ below the global critical constant in
Theorem~\ref{global}, after accounting for $C_0$.
Its remainder estimate gives the same affine upper bounds on
$(0,\infty)$, while the four-point lower bounds are already
detected on the fixed scaled window $(0,\delta\tau_1)$.
All constants in this argument are independent of a time horizon,
which completes Theorem~\ref{affineminimax}.

\subsection{Sharp recovery thresholds}
Corollary~\ref{threshold} follows by asking when the two-sided
bounds \eqref{minimaxrates} tend to zero. The reference affine
response supplies the predictor in every convergent regime. For the matched class at radius $\rho_\delta=\delta$,
the sharp orders are
\[
 \mathfrak E_{u,s}^{\delta}\asymp\delta^{3/4-s/2},\qquad
 \mathfrak E_{p,s}^{\delta}\asymp\delta^{1/4-s/2},
 \qquad0\leq s\leq2.
\]
Thus the $H^{1/2}$ pressure obstruction and the $H^{3/2}$
velocity obstruction persist throughout the affine prediction
class, including predictors that use both the initial pressure
and the initial tensor.

For non-power preparation,
$\rho_\delta=\delta^{3/4}/\log(1/\delta)$ gives the optimal
uniform pressure rate $1/\log(1/\delta)$, while
$\rho_\delta=\delta^{3/4}$ has a positive affine approximation
error. These conclusions hold about each fixed smooth background
and for data satisfying both initial matching relations.

\medskip
\noindent\textbf{Funding.} No funding was received for this work.
\par\smallskip
\noindent\textbf{Conflict of interest.} The authors declare no conflict of interest.
\par\smallskip
\noindent\textbf{Data availability.} No datasets were generated or analysed.

\end{document}